\documentclass[12pt,reqno]{amsart}
\usepackage[T1]{fontenc}
\usepackage[english]{babel}
\usepackage{amsmath,amssymb,amsthm}
\usepackage{times}
\usepackage[letterpaper,margin=1.2in]{geometry}
\usepackage{microtype}
\usepackage{needspace}
\usepackage[bookmarksnumbered,hidelinks]{hyperref}
\hypersetup{pdftitle={Spectral dynamics for the Basilica group (II)},
  pdfauthor={Hongyi Liu and Wei He},
  pdfsubject={Julia and Fatou sets of the Basilica spectral map},
  pdfkeywords={Basilica group, projective spectrum, spectral dynamics, Julia set, Fatou set}}

\numberwithin{equation}{section}
\newtheorem{thm}{Theorem}[section]
\newtheorem*{mainthm}{Main Theorem}
\theoremstyle{definition}
\newtheorem{question}[thm]{Question}
\theoremstyle{plain}
\newtheorem{lem}[thm]{Lemma}
\newtheorem{prop}[thm]{Proposition}
\newtheorem{cor}[thm]{Corollary}
\newcommand{\PP}{\mathbb P}
\newcommand{\CC}{\mathbb C}
\newcommand{\Fa}{\mathcal F(F)}
\newcommand{\Ju}{\mathcal J(F)}
\newcommand{\Sp}{p(A_\rho)}
\newcommand{\Res}{p^c(A_\rho)}
\newcommand{\core}{\Sigma_\infty}
\newcommand{\lift}{\widetilde F}
\newcommand{\TT}{\mathcal T}
\newcommand{\RR}{\mathcal R}
\newcommand{\dd}{\mathrm d}
\newcommand{\lp}{\log^{+}}
\newcommand{\avg}{\mathop{\mathrm{Av}}\nolimits}
\newcommand{\ba}{\mathbf a}
\newcommand{\bb}{\mathbf b}

\begin{document}

\title[Spectral dynamics for the Basilica group (II)]%
{Spectral dynamics for the Basilica group (II)}
\author[H. Liu]{Hongyi Liu}
\address{Hongyi Liu, School of Mathematics, Southeast University,\newline
Nanjing, Jiangsu 211189, China}
\email{hongyiliu@seu.edu.cn}
\author[W. He]{Wei He}
\address{Wei He (corresponding author), School of Mathematics,
Southeast University,\newline
Nanjing, Jiangsu 211189, China}
\email{hewei@seu.edu.cn}

\begin{abstract}
Let $\rho$ be the boundary Koopman representation of the Basilica group
with standard generators $\ba$ and $\bb$. We determine the projective
spectrum of $A_\rho=(I,\rho(\ba),\rho(\bb))$ and the Julia and Fatou
sets of the rational map
\[
 F([z_0:z_1:z_2])=[(z_0+z_2)z_0:(z_0+z_2)z_2:-z_1^2].
\]
The projective spectrum and the Julia set both coincide with the
closure of the backward orbit of the line $z_0+z_1+z_2=0$.
The projective resolvent set and the Fatou set consist precisely of
the points for which some iterate has one coordinate whose modulus
exceeds the sum of the other two moduli. The only periodic Fatou points
are the three coordinate vertices. The proof uses a logarithmic volume
on the algebraic torus for which taking an inverse image halves the
volume. Together with Jensen's formula, this identity gives a uniform
integral estimate for the proximity of the iterates to the line.
We also obtain inner and outer approximations to the projective
spectrum by finite-level spectra and finite orbit tests, respectively.
\end{abstract}

\maketitle

\section{Introduction}\label{sec:intro}

Let $\mathcal B$ be the Basilica group, let $\ba,\bb$ be its standard
generators, and let $\rho$ be the Koopman representation of $\mathcal B$
on the boundary of the regular rooted binary tree. We study the
invertibility of the operator pencil
\begin{equation}\label{eq:pencil}
 A_\rho(z)=z_0 I+z_1\rho(\ba)+z_2\rho(\bb),
 \qquad z=(z_0,z_1,z_2)\in\CC^3.
\end{equation}
Multiplying $z$ by a nonzero scalar preserves invertibility, so the
natural parameter space is the complex projective plane $\PP^2$. For $A_\rho=(I,\rho(\ba),\rho(\bb))$, the
\emph{projective spectrum} and \emph{projective resolvent set} are
\[
 \Sp=\{[z]\in\PP^2:A_\rho(z)\text{ is not invertible}\},
 \qquad \Res=\PP^2\setminus\Sp.
\]
We give a dynamical characterization of both sets.

Yang's definition of the projective spectrum \cite{Yang} applies to
any tuple of elements in a unital Banach algebra, even when the
elements do not commute. In finite dimensions
this object is the zero set of a homogeneous determinant. Its factors
and their multiplicities carry information about the tuple
\cite{HY,Ybook}. For a group acting on a rooted tree, the actions on
successive levels provide a sequence of such determinants. The question
is how much of the infinite-dimensional spectrum they recover.

There is a basic obstruction to recovering a spectrum from finite
restrictions. Invertibility on every finite level gives no uniform
bound on the inverses. For instance, let $J_n$ be the nilpotent shift
on $\CC^n$ in the standard basis $(v_j)$, with $J_n v_j=v_{j+1}$ for $j<n$ and $J_n v_n=0$.
The matrices $I-J_n$ all have spectrum $\{1\}$, but
\[
 \|(I-J_n)^{-1}v_1\|=\|v_1+\cdots+v_n\|=\sqrt n.
\]
Consequently their Hilbert space direct sum has $0$ in its spectrum.
Even the restrictions to the increasing sums of the first $n$ blocks
miss this spectral point. For the pencil \eqref{eq:pencil} we prove
that every spectral point is a limit of finite-level spectral points.

\subsection{Spectral dynamics and the Basilica group}

Self-similarity makes it possible to express a pencil on the tree
boundary as a block matrix whose entries involve the original
generators. Taking a Schur complement then acts on the coefficients
of the pencil. Grigorchuk and Nekrashevych \cite{GN} developed this
method for spectral problems in self-similar operator algebras.
Goldberg and Yang \cite{GY} studied the relation between projective
spectra and Julia sets of the resulting maps. In a related direction,
Dang, Grigorchuk and Lyubich \cite{DGL} used iterated pullbacks of
algebraic curves to study spectral measures of Schreier graphs.

The Basilica group was introduced by Grigorchuk and \.Zuk \cite{GZ}.
It can also be realized as the iterated monodromy group of the
polynomial $\zeta\mapsto\zeta^2-1$ \cite{Nek}. The Julia set considered
here belongs to a rational map of the \emph{coefficient plane}
$\PP^2$. This map comes from the operator pencil \eqref{eq:pencil}.

Several spectral problems arise from the same tree action.
D'Angeli, Donno, Matter and Nagnibeda \cite{DDMN} classified the
orbital Schreier graphs of the Basilica group. Cavaleri, D'Angeli
and Donno \cite{CDD} obtained recursive relations for characteristic
polynomials of finite Basilica Schreier graphs. Brzoska, George,
Jarvis, Rogers and Teplyaev \cite{BGJRT} proved that the graph
Laplacian has infinitely many spectral gaps and that the support of
its Kesten--von Neumann--Serre spectral measure is a Cantor set.
Bedford, Dang, Grigorchuk and Lyubich \cite{BDGL} studied the real and
complex dynamics associated with weighted adjacency operators and
the resulting density of states. In \eqref{eq:pencil} the two
generators occur with independent complex coefficients, without
their inverses. The object of interest is the full noninvertibility
locus as the three coefficients vary.

\subsection{The map and the main results}

In the first paper of this series \cite{I}, hereafter Part~I, the
Schur complement of the Basilica pencil led to the rational map
\begin{equation}\label{eq:map}
 F([z_0:z_1:z_2])=[(z_0+z_2)z_0:(z_0+z_2)z_2:-z_1^2].
\end{equation}
Wherever $F$ is defined, $[z]$ and $F([z])$ have the same spectral
status. Two elementary cases suggest how to use this recursion.
First, the generators fix the constant functions, so the line
\[
 L=\{[z]\in\PP^2:\ell(z)=0\},\qquad \ell(z)=z_0+z_1+z_2,
\]
lies in $\Sp$. Second, the three entries of $A_\rho$ are unitary.
The coordinate-domination regions
\[
 R_k=\left\{[z]\in\PP^2: |z_k|>\sum_{j\ne k}|z_j|\right\},
 \quad k=0,1,2,\qquad \RR=R_0\cup R_1\cup R_2,
\]
lie in $\Res$. Iteration allows either test to be applied at a later
point of the orbit.

For example, the two triples $(1,1,1)$ and $(1,\eta,\eta^2)$, where
$\eta=e^{\pi i/3}$, have the same coordinate moduli. Neither projective
point belongs to $L\cup\RR$. Nevertheless,
\[
 [1:1:1]\ \longmapsto\ [2:2:-1]\
       \longmapsto\ [2:-1:-4]\in R_2,
\]
whereas $1+\eta^2=\eta$ gives
\[
 [1:\eta:\eta^2]\ \longmapsto\ [1:\eta^2:-\eta]\in L.
\]
The pencil at the first point is invertible. At the second point it
is singular already on the first level of the tree, by
\eqref{eq:det} below.

With $F^0$ the identity, define
\begin{equation}\label{eq:sets}
 \core=\overline{\bigcup_{n\geq 0}F^{-n}(L)},\qquad
 U=\bigcup_{n\geq 0}F^{-n}(\RR).
\end{equation}
We take preimages along orbits defined through the indicated step,
as specified in Section~\ref{sec:prelim}. Part~I calls $\core$ the
\emph{spectral-Julia core}. Write $\Fa$ for the open set on which
the iterates form a normal family away from the extended indeterminacy
set, and $\Ju$ for its complement. Theorems~3.1 and~4.1 of Part~I
establish
\begin{equation}\label{eq:known}
 U\subseteq\Res\cap\Fa,\qquad
 \core\subseteq\Sp\cap\Ju.
\end{equation}
Part~I also proves that $U$ and $\core$ exhaust each coordinate line.
The following result answers both Questions~6.1 and~6.2 of Part~I.

\begin{mainthm}
For the Basilica tuple $A_\rho$ and the rational map \eqref{eq:map},
\begin{equation}\label{eq:main}
 \Ju=\Sp=\core,\qquad \Fa=\Res=U.
\end{equation}
The only periodic points outside $\Ju$ are the fixed point $[1:0:0]$
and the two points of the cycle $[0:1:0]\leftrightarrow[0:0:1]$.
\end{mainthm}

Thus every invertible pencil is detected by a strict inequality after
finitely many iterations. In the other direction, every neighborhood
of a spectral point contains a point whose orbit reaches $L$ in
finitely many steps. The closure in \eqref{eq:sets} is essential.
For example, a periodic orbit of exact period greater than two cannot
meet $L$, since every point of $L$ with a well-defined infinite orbit
returns to itself after two steps \cite[Section~4]{I}. All such
periodic orbits nevertheless lie in $\core$.

\subsection{Outline of the proof}

The inclusions \eqref{eq:known} reduce the spectral problem to showing
that $\core$ and $U$ exhaust $\PP^2$. There are two distinct
difficulties. An orbit that avoids $L$ can still approach it arbitrarily
closely. Also, normality of the iterates does not by itself specify
their limits. Both difficulties can be addressed by measuring inverse
images in logarithmic coordinates.

Section~\ref{sec:prelim} fixes the conventions and records the inputs
from Part~I. In Section~\ref{sec:volume} we show that the inverse image
of a set in the algebraic torus has half its logarithmic volume.
Section~\ref{sec:julia} combines this formula with Jensen's formula.
The factor $2^{-n}$ in the volume estimate compensates for the
growth of the degree $2^n$ of the homogeneous iterates. This yields
a uniform integral bound in the affine chart complementary to $L$.
The submean inequality then gives normality off $\core$.

In Section~\ref{sec:fatou} we use the same change of variables to prove
that almost every orbit enters $\RR$. Normality extends this conclusion
to every Fatou point. Section~\ref{sec:spectrum} identifies the
resolvent set and the spectrum and gives two finite approximations
to the spectrum. Section~\ref{sec:conclusions} discusses the relation
between these approximations and further questions.

\section{Preliminaries}\label{sec:prelim}

\subsection{The action and its Koopman representation}

The vertices of the regular rooted binary tree $T$ are the finite words
over $\{0,1\}$, including the empty word at the root. The children of
a word $v$ are $v0$ and $v1$. The boundary $\partial T=\{0,1\}^{\mathbb N}$
consists of infinite words. If $v$ has length $n$, the cylinder
$\partial T_v=\{vw:w\in\partial T\}$ has measure $2^{-n}$ for the
uniform Bernoulli probability measure $\mu$.

In the convention of Part~I the generators of $\mathcal B$ act by
\[
 \begin{array}{ll}
  \ba(0w)=1\bb(w),&\ba(1w)=0w,\\
  \bb(0w)=0w,     &\bb(1w)=1\ba(w).
 \end{array}
\]
These recursions apply to both finite and infinite words, with each
generator fixing the empty word. The action permutes the cylinders of
a given length and preserves $\mu$. Its Koopman representation on
$\mathcal H=L^2(\partial T,\mu)$ is
\[
 (\rho(g)\xi)(w)=\xi(g^{-1}w),\qquad
 g\in\mathcal B,\quad \xi\in\mathcal H.
\]
We follow Part~I in writing $\ba,\bb$ also for $\rho(\ba),\rho(\bb)$
when they occur as operators.

The first letter gives the unitary identification
\[
 W:\mathcal H\longrightarrow\mathcal H\oplus\mathcal H,\qquad
 W\xi=2^{-1/2}\big(\xi(0\,\cdot),\xi(1\,\cdot)\big).
\]
In this decomposition the pencil takes the form given in \cite[(2.4)]{I},
\begin{equation}\label{eq:block}
 W A_\rho(z)W^*
 =\begin{pmatrix}
    (z_0+z_2)I&z_1 I\\
    z_1\bb & z_0I+z_2\ba
   \end{pmatrix}.
\end{equation}
We use the homogeneous Schur complement reduction of \cite[Proposition~2.1]{I}.
For the quadratic map
\begin{equation}\label{eq:lift}
 \lift(z)=\big((z_0+z_2)z_0,\,(z_0+z_2)z_2,\,-z_1^2\big),
\end{equation}
$A_\rho(z)$ is invertible if and only if $A_\rho(\lift(z))$ is
invertible. This equivalence holds for every $z\in\CC^3$, including
the cases in which a block used in the reduction vanishes. The
projectivization of \eqref{eq:lift} is \eqref{eq:map}.

\subsection{Iteration and normal families}

For $n\geq 0$ set
\[
 I_n(F)=\{[z]\in\PP^2:\lift^{\,n}(z)=0\},\quad
 I_\infty(F)=\bigcup_{n\geq 1} I_n(F),\quad
 E(F)=\overline{I_\infty(F)}.
\]
Here $\lift^{\,0}$ is the identity and $I_0(F)=\varnothing$.
Since $\lift(0)=0$, the sets $I_n(F)$ increase with $n$.
For $[z]\notin I_n(F)$, all steps up to and including step $n$ are
defined and $F^n([z])=[\lift^{\,n}(z)]$. We use
\begin{equation}\label{eq:inverse}
 F^{-n}(B)=\{p\in\PP^2\setminus I_n(F):F^n(p)\in B\}
 \qquad(B\subseteq\PP^2).
\end{equation}
This convention imposes no condition on subsequent iterates.
A periodic point has a well-defined orbit and satisfies $F^d(p)=p$
for some $d\geq 1$. The least such $d$ is its exact period.

The indeterminacy set is $I_1(F)=\{[1:0:-1]\}$. The extended
indeterminacy set was computed in \cite[Proposition~2.2]{I} as
\[
 E(F)=\{[1:u:0]:|u|=1\}\cup\{[1:0:u]:|u|=1\}.
\]
We use the Fubini--Study metric on $\PP^2$ and its topology for all
closures. A point belongs to $\Fa$ if it has an open neighborhood
$V\subseteq\PP^2\setminus E(F)$ on which $\{F^n:n\geq 1\}$ is
normal. This means that every sequence in the family has a
subsequence converging uniformly on compact subsets of $V$ in the
Fubini--Study metric. In particular, every $F^n$ is holomorphic on
$V$. We define $\Ju=\PP^2\setminus\Fa$, so $E(F)\subseteq\Ju$.

\subsection{Finite levels and the line \texorpdfstring{$L$}{L}}

Let $\mathcal H_n$ be the span of the characteristic functions of the
cylinders of length $n$. These $2^n$-dimensional spaces increase with
$n$ and have dense union in $\mathcal H$. They reduce the Koopman
representation, since each group element and its inverse permute the
cylinders. Put
\[
 \rho_n=\rho|_{\mathcal H_n},\qquad
 A_{\rho_n}=(I_n,\ba_n,\bb_n),\qquad
 A_{\rho_n}(z)=z_0 I_n+z_1\ba_n+z_2\bb_n,
\]
where $I_n$ is the identity on $\mathcal H_n$, $\ba_n=\rho_n(\ba)$
and $\bb_n=\rho_n(\bb)$. The space $\mathcal H_0$ consists of the
constants and $A_{\rho_0}(z)$ acts on it by the scalar $\ell(z)$.
This explains the choice of $L$ in \eqref{eq:sets}.

We recall the determinant recursion from the proof of
\cite[Proposition~4.2]{I}. For $n\geq 1$,
\begin{equation}\label{eq:det}
 \det A_{\rho_n}(z)=\det A_{\rho_{n-1}}(\lift(z))
                  =\ell(\lift^{\,n}(z)).
\end{equation}
If $\lift^{\,n}(z)\ne 0$, the determinant vanishes precisely when
$F^n([z])\in L$. If $\lift^{\,n}(z)=0$, it vanishes automatically.
Consequently, with the convention \eqref{eq:inverse},
\begin{equation}\label{eq:finite}
 p(A_{\rho_n})=F^{-n}(L)\cup I_n(F)\qquad(n\geq 0).
\end{equation}
For instance, $[1:0:-1]$ belongs to $p(A_{\rho_1})$ although its first
image is undefined. By \cite[Proposition~4.3]{I}, $E(F)\subseteq\core$.
Taking the closure of the union in \eqref{eq:finite} therefore gives
\begin{equation}\label{eq:finiteclosure}
 \overline{\bigcup_{n\geq 0}p(A_{\rho_n})}=\core.
\end{equation}

\Needspace{9\baselineskip}
\subsection{Coordinate regions and coordinate lines}\label{sec:known}

In addition to the inclusions \eqref{eq:known}, we use two local
descriptions. Write
\[
 e_0=[1:0:0],\qquad e_1=[0:1:0],\qquad e_2=[0:0:1].
\]
The map $F$ fixes $e_0$ and interchanges $e_1$ and $e_2$.
We recall from the proofs of \cite[Propositions~3.3--3.5]{I} that
\[
 F(R_0)\subseteq R_0,\qquad
 F(R_1)\subseteq R_2,\qquad F(R_2)\subseteq R_1.
\]
On $R_k$ these results give the locally uniform limits
\begin{equation}\label{eq:limits}
 F^{2n}\longrightarrow e_k,\qquad
 F^{2n+1}\longrightarrow F(e_k).
\end{equation}
In particular, all subsequent iterates are defined once an orbit
enters $\RR$.

On the coordinate line $S_k=\{[z]:z_k=0\}$ the three closed sets
already agree. For $\{i,j,k\}=\{0,1,2\}$, \cite[Theorem~4.7]{I} gives
\begin{equation}\label{eq:lines}
 \Ju\cap S_k=\Sp\cap S_k=\core\cap S_k
   =\{[z]\in S_k:|z_i|=|z_j|\}.
\end{equation}
A point of $S_k$ with unequal remaining moduli lies in $R_i$ or $R_j$.
It follows that all points still to be classified have three nonzero
coordinates. This is precisely the domain on which logarithmic
coordinates are available.

\Needspace{8\baselineskip}
\section{Logarithmic volume}\label{sec:volume}

We work on the algebraic torus
\[
 \TT=\PP^2\setminus\bigcup_{k=0}^2 S_k
     =\{[1:x:y]:x,y\in\CC^*\}.
\]
Let $\dd A$ denote planar Lebesgue measure. In the coordinates $(x,y)$
we use the measure
\[
 \dd\nu=\frac{\dd A(x)}{|x|^2}\,\frac{\dd A(y)}{|y|^2}.
\]
In any local choice of $(\log x,\log y)$ this is ordinary Euclidean
volume. Equivalently, writing $x=re^{i\theta}$ and $y=qe^{i\varphi}$,
we have
\[
 \dd\nu=\frac{\dd r}{r}\frac{\dd q}{q}\,\dd\theta\,\dd\varphi.
\]
In particular, $\nu$ has a smooth positive density on $\TT$, although
$\nu(\TT)=\infty$.

On $D=\{(x,y)\in\TT:y\ne-1\}$ the map $F$ takes the form
\begin{equation}\label{eq:f}
 f(x,y)=(X,Y)=\left(y,-\frac{x^2}{1+y}\right).
\end{equation}
Points of $\TT$ with $y=-1$ map to $[0:0:1]$.
Throughout, $f^{-n}$ refers to orbits that stay in $\TT$ through
step $n$.

\Needspace{9\baselineskip}
\begin{lem}\label{lem:pullback}
For every Borel set $B\subseteq\TT$ and every integer $n\geq 0$,
\begin{equation}\label{eq:pullback}
 \nu(f^{-n}(B))=2^{-n}\nu(B).
\end{equation}
\end{lem}

\begin{proof}
In local logarithmic coordinates the complex derivative in
\eqref{eq:f} is
\[
 \frac{\partial(\log X,\log Y)}{\partial(\log x,\log y)}
 =\begin{pmatrix}0&1\\[2pt]2&-y/(1+y)\end{pmatrix}.
\]
Its determinant is $-2$. The real Jacobian is the squared modulus
of the complex determinant and is therefore $4$.
For $X\ne-1$, the equations $y=X$ and $x^2=-(1+X)Y$ give two
distinct inverse images. On a sufficiently small neighborhood of any such target point
the inverse branches are
\[
 g_\pm(X,Y)=\big(\pm\sqrt{-(1+X)Y},X\big).
\]
The branch images are disjoint and each branch scales $\nu$ by $1/4$. The omitted line $X=-1$ has measure zero and has no
preimage in $D$. Partitioning its complement into countably many
Borel sets on which both branches exist and applying change of variables
gives $\nu(f^{-1}(B))=2\cdot\frac14\nu(B)$. Iteration proves the lemma.
\end{proof}

The discrepancy between the real Jacobian $4$ and the number $2$ of
inverse images is the source of the factor $2^{-n}$.
For the Fatou set we apply \eqref{eq:pullback} to the complement of
$\RR$ in $\TT$. For the Julia set we apply it to neighborhoods of $L$
truncated away from the coordinate lines.

For a representative $z$ of a point in $\TT$, set
\[
 M(z)=\max_j|z_j|,\quad m(z)=\min_j|z_j|,\quad
 s([z])=\log\frac{M(z)}{m(z)},\quad
 h([z])=\lp\frac{M(z)}{|\ell(z)|}.
\]
Here $\lp a=\max\{0,\log a\}$ and $h=+\infty$ on $L\cap\TT$.
The ratios defining $s$ and $h$ are independent of the representative
$z$. The function $s$ measures the range of the logarithms of the
coordinate moduli, while $h$ measures proximity to $L$.

\Needspace{7\baselineskip}
\begin{lem}\label{lem:sectors}
The set $\TT\setminus\RR$ has finite $\nu$-measure. Moreover, there
is an absolute constant $C$ such that for $\lambda>0$ and $t\geq\log 2$,
\begin{equation}\label{eq:tube}
 \nu\{s\leq\lambda,\ h>t\}\leq C\lambda e^{-2t}.
\end{equation}
\end{lem}

\begin{proof}
Order the three coordinate moduli and divide by a coordinate of
largest modulus. After permuting the coordinates, write the result as
$[1:u:v]$ with $0<|u|\leq |v|\leq 1$. Each of the six changes of
coordinates preserves $\nu$. Indeed, interchanging $x$ and $y$ or
replacing $(x,y)$ by $(1/x,y/x)$ has determinant $-1$ in logarithmic
coordinates, and these two operations generate the permutations.

Outside $\RR$ we have $1\leq |u|+|v|$, so for each fixed $u$,
\[
 \tfrac12\leq\max\{|u|,1-|u|\}\leq |v|\leq 1.
\]
This annulus has Euclidean area at most $\pi(1-(1-|u|)^2)\leq 2\pi|u|$.
On the annulus, $|v|^{-2}\leq 4$. Thus the contribution of a single
ordering to $\nu(\TT\setminus\RR)$ is bounded by
\[
 \int_{0<|u|\leq 1} 8\pi|u|\,\frac{\dd A(u)}{|u|^2}
 = 16\pi^2.
\]
Summing over the orderings proves finiteness.

For the second assertion, $s\leq\lambda$ gives $|u|\geq e^{-\lambda}$,
and $h>t$ gives $|1+u+v|<e^{-t}$. Thus
$1<2|v|+e^{-t}$ and $|v|>1/4$. For fixed $u$ the admissible $v$ lie
in a disk of radius $e^{-t}$ and have logarithmic area at most
$16\pi e^{-2t}$. The logarithmic area of $e^{-\lambda}\leq|u|\leq 1$
is $2\pi\lambda$. Multiplying these bounds and summing over the six
orderings proves \eqref{eq:tube}.
\end{proof}

\Needspace{8\baselineskip}
\section{The Julia set}\label{sec:julia}

The complement of $L$ is an affine chart in which $[z]$ is represented
by $z/\ell(z)$. The function $h$ is the positive part of the logarithm
of the sup norm of this representative. To prove normality we will
bound the integrals of $h\circ F^n$ on compact subsets of $\TT$.
The factor $\lambda$ in \eqref{eq:tube} reflects the infinite logarithmic
volume near the coordinate lines. To choose the cutoff $\lambda$, we
first estimate the growth of $s\circ F^n$.

\subsection{Growth of the coordinate ratios}

For $R>1$ set
\[
 K_R=\{[1:x:y]:R^{-1}\leq |x|,|y|\leq R\}.
\]
The inverse image calculation in Lemma~\ref{lem:pullback} shows that
$F$ is dominant. Hence every iterate is dominant, and each component
of $\lift^{\,n}(1,x,y)$ is a nonzero polynomial. Points of $\TT$
whose orbits leave $\TT$ or become undefined by step $n$ lie in
the union of the zero sets of these components for steps $1$ through
$n$. This is a $\nu$-null set. In the integrals below we omit this
exceptional set, so $F^n$ is represented by $f^n$ almost everywhere.

\Needspace{10\baselineskip}
\begin{lem}\label{lem:moment}
For each $R>1$ there exists a constant $C_R$ such that
\begin{equation}\label{eq:moment}
 \int_{K_R}s\circ F^n\,\dd\nu\leq C_R\,2^n
 \qquad(n\geq 0).
\end{equation}
\end{lem}

\begin{proof}
Fix $n$ and let $d=2^n$. Write
$w=\lift^{\,n}(1,x,y)=(P_0,P_1,P_2)$.
By \eqref{eq:lift}, each $P_k$ has integer coefficients and total
degree at most $d$. Since $M(\lift(z))\leq 2M(z)^2$, we have
\begin{equation}\label{eq:size}
 M(w)\leq 2^{d-1}R^d\qquad\text{on }K_R.
\end{equation}

For fixed radii $r,q\in[R^{-1},R]$, denote normalized angular
averaging over $x=re^{i\theta}$, $y=qe^{i\varphi}$ by $\avg_{r,q}$.
We claim that each of the three polynomials $P=P_k$ satisfies
\begin{equation}\label{eq:lower}
 \avg_{r,q}\log|P|\geq -d\log R.
\end{equation}
Write $P(x,y)=\sum_{k=0}^i a_k(y)x^k$ with $a_i\ne 0$, and let
$c y^j$ be the leading term of $a_i(y)$. For a polynomial
$p(\zeta)=b\prod_{\ell=1}^m(\zeta-\alpha_\ell)$, Jensen's formula \cite{Ransford} gives
\[
 \frac{1}{2\pi}\int_0^{2\pi}\log|p(re^{i\theta})|\,\dd\theta
 =\log|b|+\sum_{\ell=1}^m\log\max\{r,|\alpha_\ell|\}
 \geq\log|b|+m\log r .
\]
Applying this first in $x$ and then to $a_i$ in $y$ gives
\[
 \avg_{r,q}\log|P|\geq \log|c|+i\log r+j\log q\geq-d\log R,
\]
since $|c|\geq 1$ and $i+j\leq d$. The finitely many angles where
$a_i(y)=0$ do not affect the average. The iterated integration is
justified by Tonelli's theorem applied to the nonnegative function
$d\log(2R)-\log|P|$, using \eqref{eq:size}.

Since $s([w])$ is the maximum of the nonnegative terms
$\log(M(w)/|P_k|)$, we have
\[
 s([w])\leq 3\log M(w)-\sum_{k=0}^2\log|P_k|.
\]
By \eqref{eq:size} and \eqref{eq:lower}, the angular average of the
right-hand side is at most $3d\log(2R)+3d\log R$. Integrating in
the radii with $\dd r/r$ and $\dd q/q$ proves \eqref{eq:moment}.
\end{proof}

\Needspace{8\baselineskip}
\subsection{A uniform bound for the proximity to \texorpdfstring{$L$}{L}}

The preceding estimate grows with $n$. For $h$ the decay in
\eqref{eq:pullback} will allow us to obtain a bound independent of $n$.

\begin{prop}\label{prop:height}
For each $R>1$ we have
\begin{equation}\label{eq:height}
 \sup_{n\geq 0}\int_{K_R}h\circ F^n\,\dd\nu<\infty.
\end{equation}
\end{prop}

\begin{proof}
For $t\geq\log 2$ consider the set
$B_{n,t}=\{p\in K_R:h(F^n(p))>t\}$. Split it according to whether
$s(F^n(p))\leq\lambda$ or $s(F^n(p))>\lambda$. In the first case
$p$ belongs to $f^{-n}\{s\leq\lambda,\ h>t\}$ up to a null set.
In the second case we apply Markov's inequality to
\eqref{eq:moment}. Together with \eqref{eq:pullback} and
\eqref{eq:tube}, this gives
\[
 \nu(B_{n,t})
 \leq 2^{-n}\nu\{s\leq\lambda,\ h>t\}
       +\frac{C_R\,2^n}{\lambda}
 \leq C\,2^{-n}\lambda e^{-2t}+\frac{C_R\,2^n}{\lambda}.
\]
Taking $\lambda=2^n e^t$ cancels the dependence on $n$ and yields
$\nu(B_{n,t})\leq (C+C_R)e^{-t}$. Integrating the distribution
function, we obtain
\[
 \int_{K_R}h\circ F^n\,\dd\nu
 \leq (\log 2)\nu(K_R)+(C+C_R)\int_{\log 2}^\infty e^{-t}\,\dd t .
\]
This bound is uniform in $n$.
\end{proof}

\Needspace{9\baselineskip}
\subsection{Normality off the spectral-Julia core}

\begin{thm}\label{thm:julia}
The Julia set coincides with the spectral-Julia core, $\Ju=\core$.
\end{thm}

\begin{proof}
By \eqref{eq:known} it remains to prove that
$\Omega=\PP^2\setminus\core$ is contained in $\Fa$.
Since $E(F)\subseteq\core$ by Section~\ref{sec:prelim}, all
iterates are holomorphic on $\Omega$. They omit $L$ there by the
definition of $\core$. Moreover, \eqref{eq:lines} gives
$\Ju\cap S_k=\core\cap S_k$ for $k=0,1,2$. Thus it suffices to
prove normality on $\Omega\cap\TT$.

Take a Euclidean ball $V\Subset\Omega\cap\TT$ in the $(x,y)$
coordinates and choose $R>1$ with $\overline V\subset K_R$.
For $n\geq 0$ the maps
\[
 G_n(x,y)=\frac{\lift^{\,n}(1,x,y)}
                   {\ell(\lift^{\,n}(1,x,y))}
\]
are holomorphic on $V$, satisfy $\ell(G_n)=1$, and represent $F^n$.
The functions
\[
 u_n=\lp\|G_n\|_\infty
 =\max\{0,\log|(G_n)_0|,\log|(G_n)_1|,\log|(G_n)_2|\}
\]
are nonnegative and plurisubharmonic. Indeed, on a complex line
the logarithm of the modulus of a holomorphic component is subharmonic
or identically $-\infty$, and the finite maximum above is subharmonic.
The normalization by $\ell$ gives $u_n=h\circ F^n$ almost everywhere
on $V$. Since $\dd V_{\mathrm{Euc}}=\dd A(x)\,\dd A(y)\leq R^4\dd\nu$
on $K_R$, Proposition~\ref{prop:height} yields
\[
 C_V=\sup_{n\geq 0}\int_V u_n\,\dd V_{\mathrm{Euc}}<\infty.
\]
For a compact set $K\subset V$ choose $\delta>0$ such that
$B(a,\delta)\subset V$ for all $a\in K$. The submean inequality gives
\[
 u_n(a)\leq
 \frac{1}{\operatorname{Vol}(B(0,\delta))}
 \int_{B(a,\delta)}u_n\,\dd V_{\mathrm{Euc}}
 \leq\frac{C_V}{\operatorname{Vol}(B(0,\delta))}.
\]
Hence the components of $G_n$ are locally uniformly bounded.
By Montel's theorem \cite[Theorem~1.86]{Sc}, every sequence of these
maps has a subsequence
converging locally uniformly to a holomorphic map $G$ with $\ell(G)=1$.
In particular $G$ never vanishes. Projectivizing gives locally uniform
convergence of the corresponding iterates to $[G]$. This proves
normality on $V$ and completes the proof.
\end{proof}

\Needspace{9\baselineskip}
\section{The Fatou set and periodic points}\label{sec:fatou}

\subsection{Entry into the coordinate-domination regions}

For $n\geq 0$ let
\[
 U_n=\bigcup_{j=0}^n F^{-j}(\RR).
\]
Each $U_n$ is open by the convention \eqref{eq:inverse}, and
$U=\bigcup_{n\geq 0}U_n$. The logarithmic volume of the set of points
that have yet to enter $\RR$ admits an exact formula.

\begin{prop}\label{prop:dense}
For every $n\geq 0$,
\begin{equation}\label{eq:escape}
 \nu(\TT\setminus U_n)=2^{-n}\nu(\TT\setminus\RR).
\end{equation}
Consequently $\nu(\TT\setminus U)=0$ and $U$ is dense in $\PP^2$.
\end{prop}

\begin{proof}
We claim that
\[
 \TT\setminus U_n=f^{-n}(\TT\setminus\RR).
\]
The only way an orbit starting in $\TT$ can leave $\TT$ in one
step is through a point with $y=-1$, whose image is $e_2\in R_2$.
Thus an orbit starting in $\TT$ and avoiding $\RR$ through step $n$
stays in $\TT$ through that step. Conversely, if an orbit in $\TT$
has its $n$-th image outside $\RR$, it cannot have met $\RR$ earlier,
since $F(\RR)\subseteq\RR$ by Section~\ref{sec:known}.
This proves the claim. Lemma~\ref{lem:pullback} gives \eqref{eq:escape}.

By Lemma~\ref{lem:sectors} the right-hand side tends to zero, so
$\nu(\TT\setminus U)=0$. Every nonempty open subset of $\PP^2$ meets
$\TT$ in a set of positive logarithmic volume. Hence $U$ is dense.
\end{proof}

\subsection{Limits of the iterates}

A point of $U$ has a particularly simple asymptotic behavior. If
$F^m(p)\in R_k$, then \eqref{eq:limits} yields
\begin{equation}\label{eq:even}
 \lim_{n\to\infty}F^{2n}(p)=
 \begin{cases}
  e_k,    &m\ \text{even},\\
  F(e_k), &m\ \text{odd}.
 \end{cases}
\end{equation}
The convergence is locally uniform on $F^{-m}(R_k)$, since $F^m$
maps compact subsets of this open set to compact subsets of $R_k$.
We now show that no other Fatou points occur.

\Needspace{7\baselineskip}
\begin{thm}\label{thm:fatou}
The Fatou set of $F$ is $U$. On each connected component of $\Fa$,
the even iterates converge locally uniformly to a single vertex $e_i$
and the odd iterates converge locally uniformly to $F(e_i)$.
\end{thm}

\begin{proof}
We have $U\subseteq\Fa$ by \eqref{eq:known}. Let $p\in\Fa$ and
choose an open neighborhood $V$ of $p$ on which the iterates form a
normal family. There is a subsequence $F^{2n_j}$ converging locally
uniformly on $V$ to a continuous map $g$.

For every $q\in V\cap U$, \eqref{eq:even} gives
$g(q)\in\{e_0,e_1,e_2\}$. By Proposition~\ref{prop:dense}, $V\cap U$
is dense in $V$. Since the three vertices form a closed set, continuity
implies that $g(p)=e_i$ for some $i$. The set $R_i$ is an open
neighborhood of $e_i$, so $F^{2n_j}(p)\in R_i$ for large $j$.
It follows that $p\in U$.

We now know that the open sets $F^{-m}(R_k)$ cover $\Fa$.
By \eqref{eq:even} the full sequence of even iterates has a locally
constant limit on this cover. The limit is therefore constant on each
connected component. The assertion about the odd iterates follows by
composition with $F$, which is holomorphic near each vertex.
\end{proof}

\Needspace{8\baselineskip}
\begin{cor}\label{cor:periodic}
Every periodic point of $F$ other than the fixed point $e_0$ and
the two points of the cycle $e_1\leftrightarrow e_2$ lies in $\Ju$.
In particular, every point of exact period at least $3$ belongs to $\core$.
\end{cor}

\begin{proof}
If $p\in\Fa$ has period $d$, then $F^{2n}(p)$ converges to a vertex
by Theorem~\ref{thm:fatou}. The subsequence $F^{2dn}(p)$ is identically
$p$, so $p$ is that vertex. Conversely, $e_k\in R_k\subseteq\Fa$ for
each $k$. The last assertion follows from Theorem~\ref{thm:julia}.
\end{proof}

Part~I established the inclusion in $\core$ for all points of exact
period three \cite[Theorem~5.1]{I}. The argument above treats all
periods at once. It also settles the cases of periods one and two,
where only the three vertices must be excluded.

\Needspace{10\baselineskip}
\section{The projective resolvent set and spectrum}\label{sec:spectrum}

\subsection{The global correspondence}

The dynamical results identify $\core$ and $U$ as complementary
sets. We can now use both inclusions in \eqref{eq:known} to recover
the spectral decomposition of the pencil.

\begin{thm}\label{thm:res}
For the Basilica tuple $A_\rho$ we have $\Res=U$.
Equivalently, $A_\rho(z)$ is invertible if and only if for some
$n\geq 0$ and some $k\in\{0,1,2\}$ the vector $w=\lift^{\,n}(z)$
satisfies
\[
 |w_k|>\sum_{j\ne k}|w_j|.
\]
\end{thm}

\begin{proof}
By \eqref{eq:known} and Theorems~\ref{thm:julia} and~\ref{thm:fatou},
\[
 U\subseteq\Res\subseteq\PP^2\setminus\core
   =\PP^2\setminus\Ju=\Fa=U.
\]
The strict inequality forces $w\ne 0$, so the stated criterion
is precisely membership in $U$.
\end{proof}

\begin{cor}\label{cor:spectrum}
The projective spectrum of $A_\rho$ satisfies
\[
 \Sp=\core=\Ju.
\]
\end{cor}

\begin{proof}
Taking complements in Theorem~\ref{thm:res} gives
$\Sp=\PP^2\setminus U$. Theorems~\ref{thm:fatou} and~\ref{thm:julia}
identify this complement with $\Ju=\core$.
\end{proof}

\subsection{Approximation from inside and outside}

The two descriptions in \eqref{eq:main} give finite approximations
to the same closed set. Put
\[
 \Sigma_n=p(A_{\rho_n}),\qquad K_n=\PP^2\setminus U_n .
\]
Membership in $\Sigma_n$ requires the vanishing of one
determinant. Membership in $K_n$ requires the failure of
the three strict inequalities through time $n$. If the homogeneous
orbit reaches the zero vector, all later vectors are zero and fail
the strict inequalities as well.

Let $d$ be the Fubini--Study distance. For nonempty compact sets $B$
and $C$ in $\PP^2$, write $d(p,C)=\inf_{q\in C}d(p,q)$ and
\[
 d_{\mathrm H}(B,C)=
 \max\left\{\sup_{p\in B}d(p,C),\ \sup_{q\in C}d(q,B)\right\}.
\]
In particular, if $B\subseteq C$, only the second term can be positive.

\Needspace{9\baselineskip}
\begin{prop}\label{prop:approx}
For every $n\geq 0$,
\begin{equation}\label{eq:nested}
 \Sigma_n\subseteq\Sigma_{n+1}\subseteq\Sp
 \subseteq K_{n+1}\subseteq K_n .
\end{equation}
Both $\Sigma_n$ and $K_n$ converge to $\Sp$ in the Hausdorff metric
induced by the Fubini--Study distance. Moreover,
\begin{equation}\label{eq:error}
 \nu\big((K_n\setminus\Sp)\cap\TT\big)
     =2^{-n}\nu(\TT\setminus\RR).
\end{equation}
\end{prop}

\begin{proof}
A nonzero kernel vector for $A_{\rho_n}(z)$ in $\mathcal H_n$
remains a kernel vector in $\mathcal H_{n+1}$ and in $\mathcal H$.
This proves the first two inclusions in \eqref{eq:nested}. The last
two follow from $U_n\subseteq U_{n+1}\subseteq\Res$.
By \eqref{eq:finiteclosure}, Corollary~\ref{cor:spectrum} and
Theorem~\ref{thm:res},
\[
 \overline{\bigcup_{n\geq 0}\Sigma_n}=\Sp
      =\bigcap_{n\geq 0}K_n.
\]

Let $\varepsilon>0$. The open $\varepsilon$-neighborhoods of the
$\Sigma_n$ form an increasing cover of $\Sp$. Compactness gives
one such neighborhood containing all of $\Sp$. For the outer
approximation, if arbitrarily large $n$ admitted a point of $K_n$
at distance at least $\varepsilon$ from $\Sp$, a subsequence of
these points would converge in $\PP^2$. By nesting and closedness its
limit would lie in every $K_n$ and hence in $\Sp$, a contradiction.
These two statements give the asserted Hausdorff convergence.

Finally, $\Sp\cap\TT=\TT\setminus U$ has logarithmic volume zero
by Proposition~\ref{prop:dense}. Removing it from $K_n\cap\TT$
leaves the volume unchanged. Formula \eqref{eq:error} now follows
from \eqref{eq:escape}.
\end{proof}

\Needspace{8\baselineskip}
\section{Conclusions and further remarks}\label{sec:conclusions}

For the boundary Koopman representation of the Basilica group, the
three descriptions of a spectral point are now equivalent. The pencil
is noninvertible, the coefficient lies in the Julia set, and the
coefficient can be approximated by zeros of the finite-level
determinants. In the complementary open set, the even and odd iterates
converge locally uniformly on each component. Their limits distinguish
the basin of the fixed point from the two phases of the basin of the
two-cycle.

One consequence concerns the size of the spectrum. The density of
$\nu$ on $\TT$ is smooth and strictly positive, and the three
coordinate lines have zero Fubini--Study volume. Thus
Proposition~\ref{prop:dense} and Corollary~\ref{cor:spectrum} imply
that $\Sp$ has zero Fubini--Study volume in $\PP^2$. It nevertheless
contains an algebraic curve at every level, and the union of these
curves is dense in the spectrum.

Formula \eqref{eq:error} quantifies the logarithmic volume of points
left undecided by the finite test for invertibility. For a uniform approximation one would also like to
bound the distances from points of $K_n$ to $\Sp$ and from points
of $\Sp$ to $\Sigma_n$. The volume estimate alone gives no such
pointwise bound.

\begin{question}
What are the rates of decay of
$d_{\mathrm H}(\Sigma_n,\Sp)$ and $d_{\mathrm H}(K_n,\Sp)$
in the Fubini--Study metric?
\end{question}

Part~I constructs
points of every exact period in $\core$ \cite[Proposition~5.2]{I}.
Corollary~\ref{cor:periodic} places every point of exact period greater
than two in $\Sp$. Such a point lies outside every $\Sigma_n$ by
\eqref{eq:finite}, since its orbit is defined for all time and cannot
meet $L$. This gives a second approximation problem.

\begin{question}
Are the periodic points of $F$ other than the three coordinate
vertices dense in $\Sp$?
\end{question}

\medskip
\noindent\textbf{Data availability.} No datasets were generated or
analyzed in this study.

\smallskip
\noindent\textbf{AI use disclosure.} OpenAI's Codex assisted with
organizing the arguments, checking estimates, drafting the English
text and preparing the \LaTeX{} manuscript. The authors take full responsibility for the final manuscript, including
all mathematical arguments and conclusions.

\end{document}